\documentclass[11pt,a4paper]{article}

\usepackage[body={16true cm,25.6true cm}]{geometry}
\usepackage{amsmath,amssymb,amsthm,mathtools,mathrsfs}
\usepackage{xcolor,microtype,indentfirst}
\usepackage{needspace}
\usepackage[numbers,sort&compress]{natbib}
\usepackage[colorlinks=true,linkcolor=blue,citecolor=blue,urlcolor=blue]{hyperref}
\usepackage{newtxtext,newtxmath}

\usepackage{indentfirst}
\usepackage{tikz}
\mathtoolsset{showonlyrefs}

\newtheorem{theorem}{Theorem}[section]

\newtheorem{lemma}[theorem]{Lemma}

\newtheorem{remark}[theorem]{Remark}
\numberwithin{equation}{section}

\newcommand{\D}{\mathbb D}
\newcommand{\C}{\mathbb C}
\newcommand{\R}{\mathbb R}

\newcommand{\pz}{\partial_z}
\newcommand{\pb}{\partial_{\bar z}}
\newcommand{\diver}{\operatorname{div}}
\newcommand{\curl}{\operatorname{curl}}

\newcommand{\X}{\mathscr X}
\newcommand{\ip}[2]{\langle #1,#2\rangle}

\title{\bfseries
	Strict hot spots of second Neumann eigenfunctions on simply connected Lipschitz domains in Riemannian surfaces of nonpositive curvature
	\footnote{\footnotesize The work is supported by the National Natural Science Foundation of China (No.12001276, No.12326303, No.12431018,  No.12626643).}}
\hypersetup{pdftitle={Strict hot spots of second Neumann eigenfunctions on simply connected Lipschitz domains in Riemannian surfaces of nonpositive curvature}}

\author{Haiyun Deng$^{1}$, Xuyong Jiang$^{2}$, Xiaoping Yang$^{3}$\footnote{\footnotesize E-mail: hydeng@nau.edu.cn(H. Deng), jiangxy@cczu.edu.cn(X. Jiang), xpyang@nju.edu.cn(X. Yang)} \\[12pt]
	\emph {\scriptsize $^{1}$Department of Applied Mathematics, Nanjing Audit University, Nanjing, 211815, China;}\\
	\emph {\scriptsize $^{2}$Department of Mathematics, Changzhou University, Changzhou, 213164, China;}\\
	\emph {\scriptsize $^{3}$Department of Mathematics, Nanjing University, Nanjing, 210093, China} }
\date{}

\begin{document}
	\maketitle
	
	\begin{abstract}
		We prove that every second Neumann eigenfunction on a bounded simply connected Lipschitz domain in a complete orientable Riemannian surface of nonpositive Gaussian curvature has no interior critical point. Consequently, both its maximum and minimum are attained only on the boundary, thereby verifying the strict \textit{hot spots conjecture} for this class of domains. The key step is to establish a strict two-multiplier inequality on the disk by combining a weighted orthogonality argument with H\"ormander's weighted $L^2$ estimate. To overcome the lack of global $H^2$ regularity, we apply the inequality on scaled disks and use compactness only for the zero-boundary corrections.
	\end{abstract}
	
{\bf Keywords:} Hot spots; Neumann eigenfunctions; Simply connected Lipschitz domain; Riemannian surfaces

{{\bf 2020 Mathematics Subject Classification.} Primary: 58J50, 35P05; Secondary: 35J25, 58K05.}

	\section{Introduction}
	Let $(M,g)$ be a complete orientable Riemannian surface with a smooth
	metric, and let $\Omega\subset M$ be a bounded simply connected Lipschitz
	domain. We consider the Neumann eigenvalue problem
	\begin{equation}\label{neumann}
		\begin{cases}
			-\Delta u=\mu u &\text{in }\Omega,\\
			\partial_n u=0 &\text{on }\partial\Omega ,
		\end{cases}
	\end{equation}
	where $n$ denotes the outward unit normal. Since the boundary need not be smooth, the equation is
	understood in the weak sense: $u\in H^1(\Omega)$ satisfies
	\begin{equation}\label{weak}
		\int_\Omega\ip{\nabla u}{\nabla\varphi} d A
		=\mu\int_\Omega u\varphi d A
		\qquad  \varphi\in H^1(\Omega).
	\end{equation}
	For a bounded Lipschitz domain $\Omega$, the Rellich compactness theorem
	gives the compact embedding $H^1(\Omega)\hookrightarrow L^2(\Omega)$,
	and hence the self-adjoint Dirichlet and Neumann Laplacians have discrete
	spectra. We denote the Neumann eigenvalues, counted with multiplicity, by
	\begin{equation}\label{spectrum}
		0=\mu_1(\Omega)<\mu_2(\Omega)\le\mu_3(\Omega)\le\cdots.
	\end{equation}
	Throughout the paper, we write $\mu=\mu_2(\Omega)$ and
	$\lambda_D=\lambda_1^D(\Omega)$ for the second Neumann
	eigenvalue and the first Dirichlet eigenvalue, respectively.

	Rauch's hot spots conjecture \cite{Rauch1974}, in its strict form, asserts that any eigenfunction of the second Neumann eigenvalue of a planar domain attains its maximum and minimum only on the boundary. For general domains in $\mathbb{R}^n$, the conjecture is false.  For instance, the conjecture has been proven false for certain planar multiply connected domains \cite{Burdzy1999Ann,Burdzy2005Duke}, a bounded starlike Lipschitz domain in $\R^3$ \cite{AtarBurdzy2026Arxiv} and convex domains in sufficiently high dimensions \cite{deDios2024Arxiv}. For planar domains, the hot spots conjecture has been proved for several	classes, including convex domains with two axes of symmetry \cite{JerisonNadirashvili2000JAMS}, lip domains \cite{Atar2024JAMS}, nearly circular convex domains \cite{Miyamoto2009JMP}, and triangles \cite{Judge2020Ann,Judge2022Ann}. Further results concern critical points and monotonicity on triangles
	\cite{ChenGuiYao}, and symmetry, multiplicity, and critical points on isosceles trapezoids and kites \cite{DengEtAlKites}.
	
	Recently, OpenAI \cite{OpenAI2026} stated a theorem excluding interior critical points of every second Neumann eigenfunction on smooth bounded simply connected planar domains, without a simplicity assumption. Taking the result of OpenAI as an input, Burdzy \cite{BurdzyBoundary2026} derived the non-strict hot-spots property on bounded simply connected planar domains with compact Neumann resolvent and simple first positive Neumann eigenvalue, without assuming boundary smoothness; and Ba\~nuelos \cite{Banuelos2026Arxiv} proved strict boundary attainment of the extrema of every second Neumann eigenfunction on a bounded simply connected planar Lipschitz domain.  Independently of \cite{OpenAI2026}, Deng, Jiang and Yang \cite{DengJiangYang20262} developed a near-boundary rigidity theorem and proved that  the maximum modulus of every second Neumann eigenfunction on a bounded convex planar domain is attained only on the boundary, without assuming boundary smoothness or eigenvalue simplicity. Moreover, they also proved strict boundary maximum modulus for higher Neumann eigenfunctions under suitable conditions, including all third Neumann eigenfunctions on arbitrary triangles. Pineda Montoya et al. \cite{Pineda2026Arxiv} proved that every second Neumann eigenfunction on piecewise smooth Jordan domains  with convex corners has no interior critical points.

	On  general Riemannian surfaces, Freitas \cite{Freitas2002IUMJ} constructed smooth
	rotationally symmetric metrics of strictly positive Gaussian curvature
	on the unit disk for which $\mu_2$ is simple and a corresponding
	eigenfunction attains its strict maximum at the center. Krej\v{c}i\v{r}\'ik
	and Tu\v{s}ek \cite{KT2019JDE} proved the strict
	hot spots conjecture for sufficiently thin strips about curves on
	arbitrary oriented Riemannian surfaces. In the setting of weighted manifolds,
	Hua and Sun \cite{Hua2026Arxiv} used the Hodge decomposition of one-forms to study the
	hot spots conjecture for the Ornstein--Uhlenbeck operator on certain symmetric domains
	in Gaussian space. In the hyperbolic plane, Hatcher excluded interior critical
	points for nonacute geodesic triangles \cite{HatcherTriangles2025Arxiv} and for bounded convex domains satisfying $\mu_2(\Omega)\leq1/4$ \cite{Hatcher2026Arxiv}.
	Deng, Jiang, Yang and Zou \cite{DJYZ2026Arxiv} worked directly on $\Omega$, independently of
	OpenAI’s smooth-domain theorem, and did not use any approximation by smooth domains.
	They proved that every second Neumann eigenfunction has no interior critical points
	on any bounded simply connected Lipschitz domain in $\R^2$ or $\mathbb H^2$,
	and also proved this result on $\mathbb S^2$ when $\overline\Omega$ lies in an open hemisphere and $\mu_2(\Omega)>2$.
	
	In view of the counterexample of Freitas, it is natural to ask whether
	the Euclidean and hyperbolic results continue to hold when the
	curvature varies but remains nonpositive.
	The following theorem answers this question in the affirmative for a bounded simply
	connected Lipschitz domain on a Riemannian surface with nonpositive Gaussian curvature.

	\begin{theorem}\label{main}
		Let $(M,g)$ be a complete orientable Riemannian surface with Gaussian curvature
		$K\leq0$, and let $\Omega\subset M$ be a bounded simply connected
		Lipschitz domain. Then every second Neumann eigenfunction
		$u$ satisfies
		\begin{equation}\label{noncritical}
			\nabla u(p)\ne0\qquad\text{for every }p\in\Omega.
		\end{equation}
		Consequently, the following strict hot spots results hold:
		\begin{equation}\label{strict-extrema}
			\min_{\partial\Omega}u<u(p)<\max_{\partial\Omega}u
			\qquad\text{for every }p\in\Omega.
		\end{equation}
	\end{theorem}

\begin{remark}
	The assumption that $\Omega$ is simply connected cannot be removed in Theorem \ref{main}, even when $K\equiv0$.
	In fact, we consider $\Omega=\mathbb S^1\times(0,L)$, $0<L<\pi$,
	on the flat cylinder $M=\mathbb S^1\times\R$ with metric $d\theta^2+dt^2$.
	Separation of variables gives
	\begin{align}
			\mu_2(\Omega)=\min\left\{1,\frac{\pi^2}{L^2}\right\}
		=1<\frac{\pi^2}{L^2}=\lambda_D(\Omega).
	\end{align}
	The second Neumann eigenfunction $u(\theta,t)=\cos\theta$ satisfies
	\begin{align}
			u(0,t)=1=\max_{\partial\Omega}u,\qquad u(\pi,t)=-1=\min_{\partial\Omega}u\qquad(0<t<L).
	\end{align}
	Thus both extrema are also attained in the interior, and every point
	on either of these two line segments is a critical point of $u$.
	Hence both \eqref{noncritical} and \eqref{strict-extrema} fail.
\end{remark}

	In \cite{DJYZ2026Arxiv}, we proved a strict two-multiplier
	inequality on the disk for solutions of $-\Delta U=VU$ taking values
	in a Hilbert space. The two comparison functions solve the same
	equation, with the boundary multipliers $\cos\theta$ and $\sin\theta$.
	In the hyperbolic and spherical cases, the lifting argument relies on the following holomorphic representations of the metric coefficients
	\begin{align}
		\kappa^{-1}=\|\mathbf b\|_{\ell^2}^2\quad\text{and}\quad\kappa=\|\mathbf b\|_{\mathbb C^3}^2,
	\end{align}	
	respectively, where $\mathbf b$ is holomorphic in $\mathbb D$.
	These representations allow us to lift the scalar equations associated
	with the rotated gradient to the system $-\Delta U=VU$.
	In particular, they require the metric coefficient $\kappa$ to be real analytic,
	the lifting argument does not extend directly to general smooth metrics of variable curvature.

	\medskip
	\noindent\textbf{Idea of the proof.}	
	The key step is a strict two-multiplier inequality on the unit disk.
	Under the assumptions of Theorem \ref{disk-comparison},
	for each nonzero smooth solution of $-\pb(\kappa\pz F)=\kappa mF$
	with $F(0)=0$, we construct extensions $X_1,X_2$
	of $(\cos\theta)F$ and $(\sin\theta)F$ without requiring them to solve
	this equation. We obtain
		\begin{align}
			\mathcal Q_{\kappa,m}(X_1)+\mathcal Q_{\kappa,m}(X_2)\leq \mathcal Q_{\kappa,m}(F)
			-c_*\int_\D (1-|z|^2)^2\kappa m|F|^2 dz,
		\end{align}
	where $c_*>0$. 	To construct $X_1$ and $X_2$, we write $F=zP+\bar zQ$ and choose
	the antiholomorphic function $Q$ to satisfy the weighted orthogonality
	condition \eqref{division-orthogonal}, so that H\"ormander's $L^2$
	estimate controls the only positive term in \eqref{division-energy}.

	Suppose now that $\nabla u(p_0)=0$ and choose a conformal map
	$\Psi:\D\to\Omega$ with $\Psi(0)=p_0$. The rescaled disk coefficient
	$F$ of $J\nabla u$ satisfies $F(0)=0$ and $\mathcal Q_{\kappa,m}(F)=0$.
	The difficulty is that $u$ need not belong to $H^2(\Omega)$, so
	we cannot assume that $F$ has an $H^{1/2}$ trace on the circle.
	We therefore apply the inequality to $F_R(z)=F(Rz)$ for $0<R<1$.
	The curvature condition $K\leq0$ and the bound $\mu_2(\Omega)|\Omega|<4\pi$
	allow us to choose the constant $c_*$ in \eqref{strict-radii}
	independently of $R$. Hence the right-hand side has a strictly negative
	limit as $R\to1$. By applying compactness only to the corrections
	with zero boundary values, we obtain two admissible fields whose total
	energy is negative, contradicting the nonnegativity of $E_\mu$ on $\mathscr X$.

	\medskip	\medskip
	The rest of this paper is organized as follows.
	In Section \ref{prelim}, we express the divergence--curl energy
	in conformal disk coordinates and establish the eigenvalue estimates
	and the coercivity of $\mathcal Q_{\kappa,m}$ on $H^1_0(\D;\C)$.
	Section \ref{disksec} is devoted to the proof of the strict two-multiplier
	inequality for smooth solutions on the disk. In Section \ref{proofmain},
	we apply this inequality on scaled disks and use the coercivity estimate
	to pass to the limit, completing the proof of Theorem \ref{main}.

	\section{Preliminaries and common lemmas}\label{prelim}
	Let $(M,g)$ be a complete orientable Riemannian surface with a smooth
	metric. Fix an orientation on $M$ and let $J$ denote rotation by $\pi/2$
	in the positive direction in each tangent plane. For a domain
	$\Omega\subset M$, we write $n$ for the outward unit normal and
	$\tau=Jn$ for the unit tangent along $\partial\Omega$ wherever they exist.
	We say that $\Omega\subset M$ is a Lipschitz domain if, for every boundary point $p\in\partial\Omega$,
	there exists a coordinate chart
	$\Upsilon:U\to B_1(0)$ centered at $p$ and a Lipschitz function
	$\phi:\mathbb R\to\mathbb R$ with $\phi(0)=0$ such that
	$\Upsilon(U\cap\Omega)=B_1(0)\cap D$, where $D$ is the region above the graph of $\phi$.
	The Lipschitz assumption guarantees that unit outward normal and unit tangent vectors exist almost everywhere with respect to arclength measure.
	
	For a bounded Lipschitz domain $\Omega$, the standard Rellich compactness theorem gives the compact embedding
	$H^1(\Omega)\hookrightarrow L^2(\Omega)$. Consequently, the self-adjoint Dirichlet and Neumann Laplacians
	have compact resolvents. Each has discrete spectrum and an orthonormal eigenbasis in $L^2(\Omega)$.
	The eigenvalues, counted with multiplicity, are characterized by the min--max principle.
	Let $u$ be a weak Dirichlet or Neumann eigenfunction on a bounded Lipschitz
	domain. Then $u\in H^1_0(\Omega)$ in the Dirichlet
	case and $u\in H^1(\Omega)$ in the Neumann case. In both cases, standard
	interior elliptic regularity gives $u\in C^\infty(\Omega)$.
	Global
	$H^2(\Omega)$ regularity can fail for either boundary condition, for example
	at a reentrant corner.
	The boundary H\"older estimates of Gilbarg and Trudinger \cite[Theorem 8.29]{GT1983}
	for the Dirichlet problem and of Nittka \cite[Theorem 3.14]{Nittka2011JDE}
	for the Neumann problem show that $u$ has global H\"older regularity, that is,
	\begin{equation}\label{regularity}
		u\in C^{0,\alpha}(\overline\Omega)\qquad\text{for some }0<\alpha<1.
	\end{equation}

	\subsection{The divergence--curl energy and disk coordinates}
	Let $\Omega\subset M$ be a bounded simply connected Lipschitz domain.
	Let $L^2(\Omega;T\Omega)$ denote the space of square-integrable tangent vector
	fields on $\Omega$. 
	For $Y\in L^2(\Omega;T\Omega)$, we denote its divergence and curl in the weak sense by $\diver Y$ and $\curl Y$, respectively. More precisely, for every test function $\varphi\in C_0^\infty(\Omega)$, we define
	\begin{equation}\label{dist-div-curl}
		\begin{aligned}
			\langle\diver Y,\varphi\rangle
			=-\int_\Omega\ip{Y}{\nabla\varphi}dA,\qquad
			\langle\curl Y,\varphi \rangle
			=-\int_\Omega\ip{Y}{J\nabla\varphi}dA .
		\end{aligned}
	\end{equation}
	By Cauchy--Schwarz, both pairings are bounded by
	$\|Y\|_{L^2(\Omega)}\|\nabla\varphi\|_{L^2(\Omega)}$, so they extend
	continuously to $H^1_0(\Omega)$ and hence belong to $H^{-1}(\Omega)$.
	For $h\in H^1(\Omega)$, we have $J\nabla h\in L^2(\Omega;T\Omega)$.
	Since $J$ preserves inner products, we have
	\begin{equation}\label{curl-rot-grad}
		\langle\curl(J\nabla h),\varphi \rangle=\langle\diver(\nabla h),\varphi \rangle
		=-\int_\Omega\langle\nabla h,\nabla\varphi\rangle dA
		=\langle\Delta h,\varphi\rangle .
	\end{equation}
	Thus $\curl(J\nabla h)=\diver(\nabla h)=\Delta h$ and
	$\curl(\nabla h)=\diver(J\nabla h)=0$ in the weak sense.

	We write $\curl Y\in L^2(\Omega)$ when there is an $f\in L^2(\Omega)$
	such that $\displaystyle\langle\curl Y,\varphi \rangle=\int_\Omega f\varphi dA$ for every
	$\varphi\in C_0^\infty(\Omega)$, in which case we write $\operatorname{curl} Y = f$. Define
	\begin{equation}\label{tang}
		\mathcal T(Y,\varphi)=
		\int_\Omega(\curl Y)\varphi dA
		+\int_\Omega\ip{Y}{J\nabla\varphi} dA
		\quad \text{ for }\varphi\in H^1(\Omega).
	\end{equation}
	If $Y$ is a smooth vector field, Stokes' formula gives
	\begin{equation}\label{tang-smooth}
		\mathcal T(Y,\varphi)=\int_{\partial\Omega}(Y\cdot\tau)\varphi \mathrm ds  .
	\end{equation}
	For vector fields with square-integrable divergence and curl, 
	in view of \eqref{tang-smooth}, 
	we impose the boundary condition $Y\cdot\tau=0$ weakly through the space
	\begin{equation}\label{fields}
		\mathscr X=\{Y\in L^2(\Omega;T\Omega):
		\diver Y,\curl Y\in L^2(\Omega),\
		\mathcal T(Y,\varphi)=0\text{ for every }\varphi\in H^1(\Omega)\}.
	\end{equation}
	For a vector field with square integrable divergence and curl, we define the divergence–curl energy by
	\begin{equation}\label{intrinsicenergy}
		E_\mu(Y)=\int_\Omega
		\bigl(|\diver Y|^2+|\curl Y|^2-\mu|Y|^2\bigr) dA .
	\end{equation}
	The following lemma establishes the nonnegativity of $E_\mu$ and characterizes its nullspace.
	The proof of \cite[Lemma~2.2]{DJYZ2026Arxiv} applies without change,
	since the decomposition used there requires only simple connectivity
	of $\Omega$ and is independent of the Gaussian curvature.
	\begin{lemma}\label{hodge}
		Let $\Omega $ be a bounded simply connected Lipschitz domain with $\mu_2<\lambda_D$, and set $\mu=\mu_2$.
		Then for every $Y\in\mathscr X$, we have
		\begin{equation}\label{hodge-bound}
			E_\mu(Y)\geq 0.
		\end{equation}
		For every second Neumann eigenfunction $u$, the vector field $W=J\nabla u\in\mathscr X$, and $E_\mu(W)=0$.  
		Conversely, every nonzero field in $\mathscr X$ with zero energy is of this form.
	\end{lemma}

	Since $\Omega$ is a bounded simply connected Lipschitz domain,
	$\overline\Omega$ is homeomorphic to a closed disk and admits a simply
	connected open neighborhood in $M$. By the uniformization theorem,
	we may choose a positively oriented isothermal coordinate
	$\zeta=x_1+ix_2$ on such a neighborhood, with $g=q|d\zeta|^2$,
	where $q$ is smooth and strictly positive. Since $\overline\Omega$
	is compact, $\zeta(\Omega)$ is a bounded Lipschitz Jordan domain.
	By the Riemann mapping theorem, there is a conformal map $\Phi:\D\to\zeta(\Omega)$. We set
	$\Psi=\zeta^{-1}\circ\Phi$ and write
	\begin{equation}\label{conformal}
		\kappa=(q\circ\Phi)^{-1},\qquad
		\rho=(q\circ\Phi)|\Phi'|^2,\qquad
		\Psi^* dA=\rho dz,\qquad \rho\kappa=|\Phi'|^2 .
	\end{equation}
	The function $\kappa$ is bounded above
	and below by positive constants. Since $\zeta(\Omega)$ is a bounded
	Lipschitz Jordan domain, $\Phi$ has a quasiconformal extension and
	$\Phi'\in L^{2r}(\D)$ for some $r>1$ \cite[Section~2.2]{DJYZ2026Arxiv}.
	Thus $\rho\in L^r(\D)$. For $z=x+iy$, we use
	$\pz=(\partial_x-i\partial_y)/2$ and $\pb=(\partial_x+i\partial_y)/2$.

	For a tangent field $Y$, the oriented orthonormal frame
	$e_1=q^{-1/2}\partial_{x_1}$, $e_2=q^{-1/2}\partial_{x_2}$ identifies
	each tangent plane with $\mathbb C$ via $ae_1+be_2\mapsto a+ib$.
	For $Y=Y^1e_1+Y^2e_2$, we denote its complex coefficient on
	$\zeta(\Omega)$ by $w_0=(Y^1+iY^2)\circ\zeta^{-1}$ and its
	pullback to the disk by $w=w_0\circ\Phi$.
	Clearly, $w$ is a complex-valued function on $\mathbb{D}$, which corresponds bijectively to the
	vector field $Y$ on $\Omega$, we shall therefore refer to $w$ as the
	disk coefficient of $Y$.
	Under this identification of tangent vectors with complex numbers in the disk coordinate, we have the following results.
	We refer to \cite[Lemmas~2.3 and~2.4]{DJYZ2026Arxiv} for the
	coordinate calculations, which apply to any smooth surface metric
	of the form $g=q|d\zeta|^2$.
	
	\begin{lemma}\label{disk-energy}
		Suppose that $Y,\diver Y,\curl Y$ are square integrable.
		Let $w$ denote the disk coefficient of $Y$, and define the rescaled disk coefficient 
		$F_Y = \kappa^{-1/2}w$. Then
		\begin{equation}\label{energy}
			\begin{aligned}
				\|Y\|_{L^2(\Omega)}^2
				&=\int_\D\rho\kappa|F_Y|^2 dz,\\
				\|\diver Y\|_{L^2(\Omega)}^2+\|\curl Y\|_{L^2(\Omega)}^2
				&=4\int_\D\kappa|\pz F_Y|^2 dz .
			\end{aligned}
		\end{equation}
		For a second Neumann eigenfunction $u$ and $W=J\nabla u$, the
		rescaled coefficient $F_W$ satisfies
		\begin{equation}\label{gradPDE}
			-4\pb(\kappa\pz F_W)=\mu\rho\kappa F_W .
		\end{equation}
		Moreover, the mass of $u$ and its Dirichlet integral are given by
		\begin{equation}\label{gradnorms}
			\mu^2\|u\|_{L^2(\Omega)}^2=4\int_\D\kappa|\pz F_W|^2 dz,\qquad
			\|\nabla u\|_{L^2(\Omega)}^2=\int_\D\rho\kappa|F_W|^2 dz .
		\end{equation}
	\end{lemma}

	We shall use the following lemma to verify the weak tangential
	boundary condition for the comparison fields constructed in disk coordinates.
	The proof of \cite[Lemma~2.5]{DJYZ2026Arxiv} applies here as well, since the argument
	in conformal coordinates is independent of the curvature.
	\begin{lemma}\label{admissible}
		Let $W\in\mathscr X$ and let $\beta\in C^\infty(\overline\D;\mathbb C)$
		be real on $\partial\D$. Suppose that $F_Z-\beta F_W\in H^1_0(\D)$
		and that $Z,\diver Z,\curl Z$ are square integrable. Then $Z\in\mathscr X$.
	\end{lemma}

	Set $m=\mu\rho/4$. For a complex-valued function $X$ on $\D$ with
	$\sqrt\rho X\in L^2(\D)$ and weak derivative $\pz X\in L^2(\D)$, define
	\begin{align}
		\mathcal Q_{\kappa,m}(X)=\int_\D\kappa\bigl(|\pz X|^2-m|X|^2\bigr)dz .
	\end{align}
	For a field $Y$ as in Lemma \ref{disk-energy}, substituting \eqref{energy} into the definition \eqref{intrinsicenergy} gives
	\begin{equation}\label{form-physical}
		E_\mu(Y) =4\int_\D\kappa|\pz F_Y|^2 dz-\mu\int_\D\rho\kappa|F_Y|^2 dz =4\mathcal Q_{\kappa,m}(F_Y).
	\end{equation}
	If $\mu_2<\lambda_D$, then Lemma \ref{hodge} gives $\mathcal Q_{\kappa,m}(F_Y)\geq0$ for every $Y\in\mathscr X$.
	Furthermore, for applications in Section \ref{proofmain}, we shall use the following
	coercivity of $\mathcal Q_{\kappa,m}$ on $H^1_0(\D;\C)$.

	\begin{lemma}\label{zero-coercivity}
		Let $\Omega$ be a bounded simply connected Lipschitz domain with
		$\mu_2<\lambda_D$. Then there exists a constant $c_\Omega>0$ such that
		\begin{equation}\label{strict-dir-form}
			\mathcal Q_{\kappa,m}(\xi)\geq c_\Omega\|\nabla\xi\|_{L^2(\D)}^2
			\qquad \text{ for all }\xi\in H^1_0(\D;\C).
		\end{equation}
	\end{lemma}

	\begin{proof}
		Let $Y$ be the tangent field whose disk coefficient is given by $w=\sqrt\kappa\xi$, 
		which is equivalent to the rescaled disk coefficient $F_Y=\xi$. In the isothermal
		coordinates $\zeta=x_1+ix_2$, write $\Omega_0=\zeta(\Omega)$ and
		$P+iQ=\xi\circ\Phi^{-1}\in H^1_0(\Omega_0;\C)$.
		Since $g=q|d\zeta|^2$, we have
		\begin{align}
			Y=q^{-1}\bigl(P \partial_{x_1}+Q \partial_{x_2}\bigr),\qquad  Y^\flat=P d x_1+Q d x_2.
		\end{align}
		Since $q$ is smooth
		and strictly positive on $\overline{\Omega_0}$, multiplication by $q^{-1}$ preserves $H^1$.
		Thus $Y\in H^1_0(\Omega;T\Omega)$, so $\diver Y,\curl Y\in L^2(\Omega)$.
		Integration by parts for compactly supported smooth fields, followed
		by approximation in $H^1$, gives $\mathcal T(Y,\varphi)=0$ for every
		$\varphi\in H^1(\Omega)$. Hence $Y\in\mathscr X$. 
		Together with Lemma \ref{hodge} and \eqref{form-physical}, we have $4\mathcal Q_{\kappa,m}(\xi)=E_\mu(Y)\geq0$.

		Suppose that $\xi\ne0$ and $\mathcal Q_{\kappa,m}(\xi)=0$. Then
		$Y\ne0$, and the equality case of Lemma \ref{hodge} gives $Y=J\nabla h$
		for a Neumann eigenfunction $h$ with eigenvalue $\mu=\mu_2$. 
		Since $Y\in H^1_0(\Omega;T\Omega)$ and
		$\diver(J\nabla\varphi)=\diver Y=0$, Green's formula gives,
		for every $\varphi\in C^\infty(\overline\Omega)$,
		\begin{equation}
			\begin{aligned}
				\int_{\partial\Omega}h \partial_\tau\varphi ds
				=-\int_\Omega\ip{\nabla h}{J\nabla\varphi}dA
				=\int_\Omega\ip{Y}{\nabla\varphi}dA
				=\int_{\partial\Omega}\varphi
				\ip{Y}{n}ds=0 .
			\end{aligned}
		\end{equation}
		By density of the traces of these test functions in
		$H^{1/2}(\partial\Omega)$, we have
		$\partial_\tau(h|_{\partial\Omega})=0$ in $H^{-1/2}(\partial\Omega)$.
		Since $\partial\Omega$ is connected, $h|_{\partial\Omega}=c$ almost
		everywhere for some constant $c$. Thus, $h-c\in H^1_0(\Omega)$.
		Since $\int_\Omega h\,dA=0$, the Dirichlet Rayleigh inequality
		applied to $h-c$ and the weak equation \eqref{weak} tested with $h$ give
		\begin{align}
			\lambda_D\bigl(\|h\|_{L^2(\Omega)}^2+c^2|\Omega|\bigr)
			=\lambda_D\|h-c\|_{L^2(\Omega)}^2\leq\|\nabla(h-c)\|_{L^2(\Omega)}^2
			=\|\nabla h\|_{L^2(\Omega)}^2
			=\mu\|h\|_{L^2(\Omega)}^2 .
		\end{align}
		As $\lambda_D>\mu$, this forces $h=0$ and hence $Y=0$, a contradiction.
		Thus $\mathcal Q_{\kappa,m}(\xi)>0$ for every nonzero $\xi\in H^1_0(\D;\C)$.

		Suppose that \eqref{strict-dir-form} fails, we can choose $\xi_n\in H^1_0(\D;\C)$ with
		$\|\nabla\xi_n\|_{L^2(\D)}=1$ and $\mathcal Q_{\kappa,m}(\xi_n)\to0$.
		Since $\|\nabla\xi_n\|_{L^2(\D)}=1$, Poincar\'e's inequality shows
		that $\xi_n$ is uniformly bounded in $H^1_0(\D;\C)$. Passing to a subsequence,
		we may therefore assume that $\xi_n\rightharpoonup\xi$ in
		$H^1_0(\D;\C)$ for some $\xi\in H^1_0(\D;\C)$,
		and the compact Sobolev embedding on the disk gives
		$\xi_n\to\xi$ strongly in $L^{2r/(r-1)}(\D;\C)$.
		Since $\kappa$ is bounded and $m=\mu\rho/4$, we have
		$\kappa m\in L^r(\D)$ for some $r>1$, then H\"older's inequality gives
		\begin{align}
			\int_\D \kappa m|\xi_n-\xi|^2dz\leq \|\kappa m\|_{L^r(\D)}\|\xi_n-\xi\|_{L^{2r/(r-1)}(\D)}^2\to 0 .
		\end{align}
		Therefore, we have $\int_\D\kappa m|\xi_n|^2dz\to
		\int_\D\kappa m|\xi|^2dz$. Since $\sqrt\kappa \pz\xi_n$
		converges weakly to $\sqrt\kappa \pz\xi$ in $L^2(\D)$, weak lower
		semicontinuity gives
		$0\leq\mathcal Q_{\kappa,m}(\xi)
		\leq\liminf_{n\to\infty}\mathcal Q_{\kappa,m}(\xi_n)=0 $.
		Therefore, the strict positivity gives $\xi=0$.
		Finally, integration by parts yields the identity
		$4\|\pz\eta\|_{L^2(\D)}^2=\|\nabla\eta\|_{L^2(\D)}^2$ 
		for all $\eta\in H^1_0(\D;\C)$. 
		By applying this identity to $\xi_n$ and recalling that 
		$\int_\D\kappa m|\xi_n|^2 dz\to\int_\D\kappa m|\xi|^2 dz=0$, we have
		\begin{align}
			0<\frac{\inf_\D\kappa}{4}\leq \int_\D\kappa|\pz\xi_n|^2 dz
			=\mathcal Q_{\kappa,m}(\xi_n)+\int_\D\kappa m|\xi_n|^2 dz
			\to 0 .
		\end{align}
		This contradiction proves \eqref{strict-dir-form}.
	\end{proof}

	\subsection{Eigenvalue comparison on surfaces of nonpositive curvature}
	We now assume that $K\leq0$. In the isothermal coordinate
	$\zeta$ introduced above, this assumption implies that $\log q$
	is subharmonic on $\zeta(\Omega)$. 
	We can therefore apply the eigenvalue estimates for planar domains with density $q$
	to obtain a strict inequality between the second Neumann eigenvalue and the first Dirichlet eigenvalue.
	For related eigenvalue comparisons via the Hodge Laplacian on
	one-forms, see Hua, M\"unch and Zhang \cite{Hua2026MA}.

	\begin{lemma}\label{gap}
		Let $\Omega$ be a bounded simply connected Lipschitz domain in a
		complete orientable Riemannian surface with $K\leq0$.
		Let $j'_{1,1}$ and $j_{0,1}$ denote the first positive zeros of $J'_1$ and $J_0$, respectively. Then
		\begin{equation}\label{gap-eq}
			\mu_2(\Omega) |\Omega| \leq\pi j'^2_{1,1}<4\pi<\pi j^2_{0,1}
			\leq\lambda_D(\Omega) |\Omega| .
		\end{equation}
		In particular, we have $\mu_2(\Omega)<\lambda_D(\Omega)$.
	\end{lemma}
\begin{proof}		
	Let $\zeta$ be the isothermal coordinate on a neighborhood of
	$\overline\Omega$ used to define $\kappa$ and $\rho$ in \eqref{conformal}.
	The image $D=\zeta(\Omega)$ is a bounded simply connected Lipschitz domain,
	and $q$ is smooth and positive on a neighborhood of $\overline D$.
	For $0\neq v\in H^1(\Omega)$, set $v_0=v\circ\zeta^{-1}$.
	Conformal invariance of the Dirichlet integral together with the change of variables yields
	\begin{align}
		\frac{\int_\Omega|\nabla v|^2 d A}{\int_\Omega|v|^2 d A}
		=\frac{\int_D|\nabla v_0|^2 d x}{\int_D q|v_0|^2dx},
		\qquad
		\int_\Omega vdA=\int_D qv_0dx .
	\end{align}
	Therefore $\mu_2(\Omega)$ is the first positive Neumann eigenvalue on
	$D$ with density $q$: 
	\begin{align}\label{weighted_neumann}
		-\Delta u = \mu q u \text{ in } D,\quad \frac{\partial u}{\partial n} = 0 \text{ on } \partial D.
	\end{align}
	The curvature formula gives $\Delta\log q=-2q(K\circ\zeta^{-1})\geq0$,
	and total mass $\int_D q dx=|\Omega|$,
	thus, by Girouard and Polterovich \cite[Theorem 1.4.2, Remark 1.4.5]{Girouard2010MM}, we obtain
	\begin{align}
		\mu_2(\Omega)|\Omega| \leq \pi\mu_2(\D) =  \pi j'^2_{1,1}.
	\end{align}
	%where $\D$ is unit disk with standard Euclidean metric.
	
	For the Dirichlet case, 
	similarly to the Neumann eigenvalue case, $\lambda_D(\Omega)$ is the first positive Dirichlet eigenvalue on
	$D$ with density $q$: 
	\begin{align}\label{weighted_dirichlet}
		-\Delta v = \lambda_D q v \text{ in } D,\quad v = 0 \text{ on } \partial D.
	\end{align}
	If the boundary of $D$ consists of a finite number of piecewise smooth arcs,
	then Nehari \cite[Theorem I]{Nehari1958PJM} gives
	\begin{align} \label{Faber-Krahn}
		\lambda_D(\Omega)|\Omega|\geq\pi\lambda_D(\D)=\pi j_{0,1}^2 .
	\end{align}
	For a general bounded Lipschitz domain $\Omega$, we choose a sequence of smooth simply
	connected domains $\Omega_s \subset \Omega$ such that $\Omega_s$ increases to
	$\Omega$ and $|\Omega_s| \to |\Omega|$ as $s \to \infty$. 
	The Dirichlet variational principle then gives $\lambda_D(\Omega_s)\to\lambda_D(\Omega)$. 
	Passing to the limit in \eqref{Faber-Krahn}, we conclude that \eqref{Faber-Krahn}
	holds for the general Lipschitz domain $\Omega$.
\end{proof}

	\begin{lemma}\label{pointwise-density}
		For every conformal parameter $\Psi:\D\to\Omega$ and every $z\in\D$, we have
		\begin{equation}\label{density-bound}
			(1-|z|^2)^2\rho(z)\leq\frac{|\Omega|}{\pi},\qquad
			\frac{\mu}{4}(1-|z|^2)^2\rho(z)\leq\frac{j'^2_{1,1}}{4}<1 .
		\end{equation}
		where $\rho$ is defined in \eqref{conformal}.
	\end{lemma}
	
	\begin{proof}
		The curvature formula gives $\Delta\log\rho=-2(K\circ\Psi)\rho\geq0$,
		then we have $\Delta\rho=\rho(\Delta\log\rho+|\nabla\log\rho|^2)\geq0$.
		Applying the mean-value inequality on the disk $|z|<r$ and
		letting $r\to1$, we obtain
		\begin{align}
			\rho(0)\leq\lim_{r\to1}\frac{1}{\pi r^2}
			\int_{|z|<r}\rho(z) dz
			=\frac{1}{\pi}\int_\D\rho(z)dz
			=\frac{|\Omega|}{\pi}.
		\end{align}
		To estimate $\rho$ at an arbitrary $z\in\mathbb D$, consider the disk automorphism
		$\varphi_z(w)=(w+z)/(1+\bar z w)$, which satisfies $\varphi_z(0)=z$ and $\varphi_z'(0)=1-|z|^2$.
		The composition $\Psi\circ\varphi_z$ provides another conformal parametrization of $\Omega$,
		with area density $\rho_z=(\rho\circ\varphi_z)|\varphi_z'|^2$.
		Applying the estimate at the origin to this parametrization yields
		\begin{align}
			(1-|z|^2)^2\rho(z)=\rho_z(0)\leq\frac{1}{\pi}\int_\D\rho_z(w)dw=\frac{|\Omega|}{\pi}.
		\end{align}
		Multiplying by $\mu/4$ and using \eqref{gap-eq}, we conclude that
		\begin{align}
			\frac{\mu}{4}(1-|z|^2)^2\rho(z)\leq\frac{\mu|\Omega|}{4\pi}\leq\frac{j'^2_{1,1}}{4}<1 .
		\end{align}
		This proves the lemma.
	\end{proof}

	\section{A strict two-multiplier inequality on the disk}\label{disksec}
	
	Let $\kappa$ and $m$ be smooth positive functions on $\overline\D$, and put
	\begin{equation}\label{disk-weights}
		d(z)=1-|z|^2,\qquad \Theta=-\pz\pb\log\kappa,\qquad
		\mathcal Q_{\kappa,m}(X)
		=\int_\D\kappa\bigl(|\pz X|^2-m|X|^2\bigr) dz .
	\end{equation}
	For a nonzero smooth solution $F$ of
	$-\pb(\kappa\pz F)=\kappa mF$ in $\D$ with $F(0)=0$,
	we construct extensions of $(\cos\theta)F$ and $(\sin\theta)F$ whose total energy is
	strictly less than $\mathcal Q_{\kappa,m}(F)$. The quantitative bound
	below will be used when passing to the limit on a Lipschitz domain.
	
	\begin{theorem}\label{disk-comparison}
		Suppose that for some $\sigma<1$ and $L\geq0$,
		\begin{equation}\label{disk-hyp}
			m d^2\leq\sigma,\qquad 0\leq \Theta d^2\leq L\qquad\text{in }\D .
		\end{equation}
		Let $F\in C^\infty(\overline\D;\C)$ satisfy
		\begin{equation}\label{disk-base-eq}
			-\pb(\kappa\pz F)=\kappa m F\quad\text{in }\D,\qquad F(0)=0 .
		\end{equation}
		There exist $X_1,X_2\in H^1(\D;\C)$ with
		$X_1|_{\partial\D}=(\cos\theta)F|_{\partial\D}$ and
		$X_2|_{\partial\D}=(\sin\theta)F|_{\partial\D}$ such that
		\begin{equation}\label{disk-strict}
			\mathcal Q_{\kappa,m}(X_1)+\mathcal Q_{\kappa,m}(X_2)
			\leq\mathcal Q_{\kappa,m}(F)
			-\frac{1-\sigma}{2(L+2)}\int_\D d^2\kappa m|F|^2 dz .
		\end{equation}
	\end{theorem}
	
	\subsection{The extensions of the two boundary values}
	
	To construct the two comparison functions in Theorem \ref{disk-comparison},
	we first extend $zF$ and $\bar zF$ from the circle. Write
	$F=zP+\bar zQ$ and set
	\begin{equation}\label{division}
		\begin{aligned}
			F_+&=z^2P+Q=zF+(1-|z|^2)Q,\\
			F_-&=P+\bar z^2Q=\bar zF+(1-|z|^2)P.
		\end{aligned}
	\end{equation}
	The factor $1-|z|^2$ vanishes at $z=e^{i\theta}$, so
	$F_+=e^{i\theta}F$ and $F_-=e^{-i\theta}F$ on the circle.
	We therefore define $X_1$ and $X_2$ by
	\begin{align}\label{comparison-functions}
		X_1=\frac{F_++F_-}{2},\qquad X_2=\frac{F_+-F_-}{2i}.
	\end{align}
		For every such decomposition of $F$,
		we have $X_1|_{\partial\D}=(\cos\theta)F|_{\partial\D}$ and $X_2|_{\partial\D}=(\sin\theta)F|_{\partial\D}$.

	\begin{lemma}\label{energy-difference}
		If $P,Q\in H^1(\D;\C)$ satisfy \eqref{division} and $\pz Q=0$, then
		\begin{align}
			&\mathcal Q_{\kappa,m}(F_+)+\mathcal Q_{\kappa,m}(F_-)
			-2\mathcal Q_{\kappa,m}(F) \notag\\
			&=\int_\D d^2\left\{\kappa^{-1}|\pb(\kappa P)|^2
			-\kappa(\Theta+m)|P|^2-\kappa m|Q|^2\right\} dz .
			\label{division-energy}
		\end{align}
	\end{lemma}
	
	\begin{proof}
		Since $\pz Q=0$ and $\pz\bar z=0$, differentiating \eqref{division} gives
		\begin{align}\label{pz-division}
			\pz F_+ =2zP+z^2\pz P,\qquad
			\pz F_- =\pz P,\qquad
			\pz F    =P+z\pz P .
		\end{align}
		Since $\pb(d^2)=-2zd$ and $\pz\pb(d^2)=4|z|^2-2$, 
		expansion of the squares in \eqref{pz-division} yields
		\begin{equation}
			\begin{aligned}
				|\pz F_+|^2+|\pz F_-|^2-2|\pz F|^2&=d^2|\pz P|^2-4d \operatorname{Re}(z\pz P\bar P)+(4|z|^2-2)|P|^2\\
				&=d^2|\pz P|^2+2\operatorname{Re}\bigl(\pb(d^2)\pz P\bar P\bigr)+\pz\pb(d^2)|P|^2 .
			\end{aligned}
		\end{equation}
		First suppose that $P\in C^\infty(\overline\D;\C)$.
		Since $d^2$ and its first derivatives vanish on the circle,
		integration by parts gives
		\begin{equation}\label{eq:xx1}
			\begin{aligned}
				&\int_\D\kappa\bigl(|\pz F_+|^2+|\pz F_-|^2-2|\pz F|^2\bigr)dz\\
				&=\int_\D d^2\Bigl\{\kappa|\pz P|^2
				-2\operatorname{Re}\pb(\kappa \pz P \bar P)
				+\pz\pb(\kappa|P|^2)\Bigr\}dz\\
				&=\int_\D d^2\Bigl\{\kappa|\pb P|^2
				+2\operatorname{Re}\bigl((\pb\kappa)P\overline{\pb P}\bigr)
				+(\pz\pb\kappa)|P|^2\Bigr\}dz .
			\end{aligned}
		\end{equation}
		Expanding the square of the modulus of $\pb(\kappa P)=\kappa\pb P+(\pb\kappa)P$, we obtain
		\begin{align}\label{eq:xx2}
			\kappa^{-1}|\pb(\kappa P)|^2 =\kappa|\pb P|^2+2\operatorname{Re}\bigl((\pb\kappa)P\overline{\pb P}\bigr)+\kappa^{-1}|\pb\kappa|^2|P|^2 .
		\end{align}
		Since $\kappa$ is real, we have $\pz\kappa=\overline{\pb\kappa}$ and hence
		\begin{align}\label{eq:xx3}
			\pz\pb\kappa-\frac{|\pb\kappa|^2}{\kappa}=\kappa\pz\left(\frac{\pb\kappa}{\kappa}\right)
			=\kappa\pz\pb\log\kappa=-\kappa\Theta .
		\end{align}
		Substituting \eqref{eq:xx2} and \eqref{eq:xx3} into \eqref{eq:xx1}, we obtain
		\begin{align}\label{eq:xxx4}
			\int_\D\kappa\bigl(|\pz F_+|^2+|\pz F_-|^2-2|\pz F|^2\bigr)dz=
			\int_\D d^2\Bigl\{\kappa^{-1}|\pb(\kappa P)|^2-\kappa\Theta|P|^2\Big\}dz 
		\end{align}
		The resulting integral identity extends to $P\in H^1(\D;\C)$ by
		density, since both sides involve only $P$ and its first derivatives.

		Finally, expanding the squared moduli in \eqref{division} gives
		\begin{equation}
			\begin{aligned}
				|F_+|^2 &= |z|^4|P|^2+|Q|^2+2\operatorname{Re}(z^2P\overline Q),\\
				|F_-|^2 &= |P|^2+|z|^4|Q|^2+2\operatorname{Re}(z^2P\overline Q),\\
				|F|^2   &= |z|^2(|P|^2+|Q|^2)+2\operatorname{Re}(z^2P\overline Q).
			\end{aligned}
		\end{equation}
		Thus
		\begin{align}\label{eq:xxx5}
			|F_+|^2+|F_-|^2-2|F|^2= (1-2|z|^2+|z|^4)(|P|^2+|Q|^2)= d^2(|P|^2+|Q|^2).
		\end{align}
		Substituting \eqref{eq:xxx4} and \eqref{eq:xxx5} into the
		derivative and potential terms, respectively, gives
		\begin{equation}
			\begin{aligned}
				&\mathcal Q_{\kappa,m}(F_+)+\mathcal Q_{\kappa,m}(F_-)
				-2\mathcal Q_{\kappa,m}(F)\\
				&=\int_\D\kappa\bigl(|\pz F_+|^2+|\pz F_-|^2-2|\pz F|^2\bigr) dz
				-\int_\D\kappa m\bigl(|F_+|^2+|F_-|^2-2|F|^2\bigr) dz\\
				&=
				\int_\D d^2\bigl(\kappa^{-1}|\pb(\kappa P)|^2-\kappa\Theta|P|^2\bigr) dz
				-\int_\D d^2\kappa m\bigl(|P|^2+|Q|^2\bigr) dz\\
				&=\int_\D d^2\Bigl\{\kappa^{-1}|\pb(\kappa P)|^2
				-\kappa(\Theta+m)|P|^2-\kappa m|Q|^2\Bigr\} dz .
			\end{aligned}
		\end{equation}
		This proves the lemma.
	\end{proof}
	
	\subsection{The choice of the antiholomorphic part}
	The positive term in \eqref{division-energy} involves $\pb(\kappa P)$.
	We choose $Q$ so that this term can be estimated by the equation for $F$.
	For the decomposition $F=zP+\bar z Q$, define, for $z\ne0$,
	\begin{equation}\label{minimal-field}
		A=\kappa^{-1}\pb\bigl(\kappa(F-\bar z Q)\bigr)=\frac z\kappa \pb(\kappa P),\qquad w=\frac{\kappa d^2}{|z|^2}.
	\end{equation}
	The next lemma selects $Q$ by requiring $A$ to be orthogonal to the kernel of $\pz$ in $L^2(\D,w dz)$.
	\begin{lemma}\label{division-choice}
		Let $F\in C^\infty(\overline\D;\C)$ with $F(0)=0$. There exists an
		antiholomorphic function $Q$, smooth up to the boundary circle, 
		such that $Q(0)=\pb F(0)$ and
		\begin{equation}\label{division-orthogonal}
			\int_\D wA\overline\ell  dz=0
			\qquad\text{ for all } \pz\ell=0\text{ in }\D\setminus\{0\} \text{ and }\ell\in L^2(\D,w  dz).
		\end{equation}
		For this choice of $Q$, the quotient $P=(F-\bar z Q)/z$ extends to a function in $H^1(\D;\C)$.
	\end{lemma}
	
	\begin{proof}
		Write $a_0=\pb F(0)$ and seek $Q$ of the form $Q=a_0+\bar z q$ with $q$ antiholomorphic.
		To derive the equation for $q$, first suppose that $q$ is smooth up to the circle and
		take $\ell=\bar zb$ with $b$ an antiholomorphic polynomial.
		Integrating by parts on $\D_\varepsilon=\{\varepsilon<|z|<1\}$ and using
		$\pb\overline b=0$ and $\pb(d^2/\bar z)=-(1-|z|^4)/\bar z^2$, we obtain
		\begin{equation}
			\begin{aligned}
				\int_{\D_\varepsilon} wA\overline{\bar z b} dz
				&=\int_{\D_\varepsilon}\pb\bigl(\kappa(F-\bar z Q)\bigr)\frac{d^2}{\bar z}\overline b dz\\
				&=\int_{\D_\varepsilon}\kappa(1-|z|^4)\frac{F-\bar z Q}{\bar z^2}\overline b dz
				+\frac12\int_{\partial\D_\varepsilon}\kappa(F-\bar z Q)\frac{d^2}{\bar z}\overline b(n_1+i n_2)ds ,
			\end{aligned}
		\end{equation}
		where $n=(n_1, n_2)$ is the outward unit normal to $\D_\varepsilon$.
		On $|z|=1$ the boundary integrand vanishes because $d=0$.
		On $|z|=\varepsilon$, we have $F-\bar z Q=O(\varepsilon)$ since
		$F(0)=0$ and $Q$ is bounded near $0$. Hence the absolute value of the
		inner boundary term is bounded by
		\begin{align}
			C\int_{|z|=\varepsilon}\frac{|F-\bar z Q|}{\varepsilon}ds
			\le C\varepsilon .
		\end{align}
		Letting $\varepsilon\to 0$ and substituting $Q=a_0+\bar z q$, we obtain
		\begin{equation}\label{moment-equation}
			\int_\D wA\overline{\bar z b} dz
			=\int_\D\kappa(1-|z|^4)
			\left(\frac{F-a_0\bar z}{\bar z^2}-q\right)\overline b dz .
		\end{equation}
		
		Put $\omega=1-|z|^4$ and let $\mathcal H_\omega$ be the space of
		antiholomorphic functions in $L^2(\D,\omega dz)$.
		For $b\in\mathcal H_\omega$ and $|z|\le 1/2$, 
		the mean-value inequality for the subharmonic function $|b|^2$ therefore gives
		\begin{align}\label{eq:xxx6}
			|b(z)|^2\le C\int_{B_{1/4}(z)}|b(t)|^2 dt\le C\int_\D\omega(t)|b(t)|^2 dt .
		\end{align}
		Set $H=(F-a_0\bar z)/\bar z^2$. Since $F(0)=0$ and $a_0=\pb F(0)$, 
		Taylor expansion gives $H=O(|z|^{-1})$ near $0$. 
		Taking the supremum in \eqref{eq:xxx6} over $|z|\le 1/2$ and using
		$|H(z)|\le C/|z|$, we obtain
		\begin{align}\label{moment-inner-est}
			\left|\int_{|z|\le 1/2}\kappa\omega H\overline b dz\right|
			\le C\sup_{|z|\le 1/2}|b(z)|\int_{|z|\le 1/2}\frac{ dz}{|z|}
			\le C\|b\|_{L^2(\D,\omega dz)} .
		\end{align}
		On the annulus $1/2<|z|<1$, both $\kappa$ and $H$ are bounded, so the Cauchy--Schwarz inequality yields
		\begin{align}\label{moment-outer-est}
			\left|\int_{1/2<|z|<1}\kappa\omega H\overline b dz\right|
			\le \left(\int_{1/2<|z|<1}\kappa^2\omega|H|^2 dz\right)^{1/2}\|b\|_{L^2(\D,\omega dz)}\le C\|b\|_{L^2(\D,\omega dz)} .
		\end{align}
		Combining the two estimates above shows that the map $b\mapsto\int_\mathbb D\kappa\omega H\overline b\,dz$
		defines a bounded conjugate-linear functional on $\mathcal H_\omega$.
		Thus the Riesz representation theorem gives a unique $q\in\mathcal H_\omega$ satisfying
		\begin{equation}\label{antiholo-projection}
			\int_\D\kappa\omega q\overline b dz
			=\int_\D\kappa\omega H\overline b dz\qquad\text{ for all }b\in\mathcal H_\omega.
		\end{equation}
		We next show that $q\in C^\infty(\overline\D)$,
		so that the integration by parts in \eqref{moment-equation} is justified.
		For every antiholomorphic polynomial $b$, \eqref{moment-equation}
		and \eqref{antiholo-projection} then give
		\begin{equation}\label{polynomial-orthogonal}
			\int_\D wA\overline{\bar z b}\,dz
			=\int_\D\kappa\omega(H-q)\overline b\,dz=0 .
		\end{equation}

		For $\theta\in\mathbb R$, write $v_\theta(z)=v(e^{i\theta}z)$.
		We first show that $\theta\mapsto q_\theta$ is smooth from $\mathbb R$ into $\mathcal H_\omega$.
		For $b\in\mathcal H_\omega$, the function
		$b_{-\theta}$ also belongs to $\mathcal H_\omega$, 
		taking $b_{-\theta}$ as the test function in \eqref{antiholo-projection}, change of variables gives
		\begin{equation}\label{rotated-moment-form}
			\int_\D\kappa_\theta\omega q_\theta\overline b dz
			=\int_\D\kappa_\theta\omega H_\theta\overline b dz
			\qquad(b\in\mathcal H_\omega).
		\end{equation}
		Each angular derivative of $\kappa_\theta H_\theta$ is $O(|z|^{-1})$ 
		near the origin and bounded on the outer annulus, uniformly in $\theta$.
		Thus the estimates in \eqref{moment-inner-est} and \eqref{moment-outer-est} apply to these derivatives as well.
		Let $g_\theta\in\mathcal H_\omega$ be the Riesz representative
		of the functional $b\mapsto\int_\D\kappa_\theta\omega H_\theta\overline b dz$
		with respect to the inner product with weight $\omega$. Thus
		\[
		\langle g_\theta,b\rangle_{\mathcal H_\omega}
		=\int_\D\omega g_\theta\overline b dz
		=\int_\D\kappa_\theta\omega H_\theta\overline b dz
		\qquad(b\in\mathcal H_\omega).
		\]
		Applying the estimates in \eqref{moment-inner-est} and \eqref{moment-outer-est}
		to the angular increment of $\kappa_\theta H_\theta$ gives
		\begin{equation}\label{riesz-angular-increment}
			\bigl|\langle g_{\theta+s}-g_\theta,b\rangle_{\mathcal H_\omega}\bigr|
			=\left|\int_\D\omega
			(\kappa_{\theta+s}H_{\theta+s}-\kappa_\theta H_\theta)\overline b dz\right|
			\le C|s| \|b\|_{\mathcal H_\omega}.
		\end{equation}
		Therefore, we have $\|g_{\theta+s}-g_\theta\|_{\mathcal H_\omega}\le C|s|$, 
		which implies that $g_\theta$ depends continuously on $\theta$ in $\mathcal H_\omega$. 
		Furthermore, applying the two integral estimates to the Taylor remainders of 
		$\kappa_\theta H_\theta$ at each order likewise yields smooth dependence 
		of $g_\theta$ on $\theta$ in $\mathcal H_\omega$.
		For $v,b\in\mathcal H_\omega$, define $T_\theta$ by
		\[
		\langle T_\theta v,b\rangle_{\mathcal H_\omega}
		=\int_\D\kappa_\theta\omega v\bar b dz .
		\]
		This form is coercive with lower bound $\min_{\overline\D}\kappa>0$.
		Moreover, $\theta\mapsto\kappa_\theta$ is smooth in $L^\infty(\D)$,
		so $T_\theta$ and its inverse depend smoothly on $\theta$ in operator norm.
		Equation \eqref{rotated-moment-form} now gives $q_\theta=T_\theta^{-1}g_\theta$,
		and hence $\theta\mapsto q_\theta$ is smooth in $\mathcal H_\omega$.

		We now show that $q\in C^\infty(\overline\D)$.
		Since $q$ is antiholomorphic, write
		$q(z)=\sum_{j\ge0}c_j\bar z^j$. For each integer $N\ge1$, we have
		\begin{align}
			q_\theta(z)=q(e^{i\theta}z)
			=\sum_{j\ge0}c_j\bigl(\overline{e^{i\theta}z}\bigr)^j
			=\sum_{j\ge0}e^{-ij\theta}c_j\bar z^j, \qquad  \left.\partial_\theta^N q_\theta(z)\right|_{\theta=0}
			=\sum_{j\ge1}(-ij)^N c_j\bar z^j .
		\end{align}
		By the definition of the weighted norm, integration in polar coordinates gives
		\begin{align}
			\|\bar z^j\|_{\mathcal H_\omega}^2=\int_\D(1-|z|^4)|z|^{2j} dz=2\pi\int_0^1(1-r^4)r^{2j+1} dr=\frac{2\pi}{(j+1)(j+3)} .
		\end{align}
		Since $\theta\mapsto q_\theta$ is smooth in $\mathcal H_\omega$, its $N$-th derivative belongs to this space.
		Because $\omega$ is radial and $\int_0^{2\pi}e^{i(k-j)\varphi}\,d\varphi=0$ whenever $j\neq k$, the powers $\bar z^j$ are mutually orthogonal.
		Applying Parseval's identity to the expansion of the derivative yields
		\begin{align}
			\left\|\left.\partial_\theta^N q_\theta\right|_{\theta=0}\right\|_{\mathcal H_\omega}^2
			=\sum_{j\ge1}|(-ij)^Nc_j|^2\|\bar z^j\|_{\mathcal H_\omega}^2
			=2\pi\sum_{j\ge1}\frac{j^{2N}|c_j|^2}{(j+1)(j+3)}<\infty .
		\end{align}
		For any integer $k\ge0$, taking $N=k+2$ and applying Cauchy--Schwarz gives
		\begin{align}
			\sum_{j\ge1}j^k|c_j|\le \left(\sum_{j\ge1}j^{2k+2}|c_j|^2\right)^{1/2}
			\left(\sum_{j\ge1}j^{-2}\right)^{1/2}<\infty .
		\end{align}
		Thus the series for $q$ and all its derivatives converge uniformly on
		$\overline\D$. In particular, $Q=a_0+\bar z q$ is smooth up to the circle.

		Since $F(0)=0$ and $Q(0)=\pb F(0)$, the Taylor expansion at $0$ yields
		$F-\bar z Q=z\pz F(0)+R$, where $|R(z)|\le C|z|^2$ and $|\nabla R(z)|\le C|z|$.
		For $z\neq 0$ near the origin, we therefore have
		\begin{align} \label{eq:yy1}
			P=\pz F(0)+\frac{R}{z},\qquad|\nabla P|\le\frac{|\nabla R|}{|z|}+C\frac{|R|}{|z|^2}\le C .
		\end{align}
		Hence $P\in H^1(\D;\C)$. Since $\kappa$ is smooth and positive
		on $\overline\D$, it follows from \eqref{minimal-field} that
		\begin{align}
			\int_\D w|A|^2dz=\int_\D\frac{d^2}{\kappa}|\pb(\kappa P)|^2dz\le C\|P\|_{H^1(\D;\C)}^2<\infty .
		\end{align}
		To pass to an arbitrary $\ell$ in \eqref{division-orthogonal},
		observe that $w\sim |z|^{-2}$ near $0$, so weighted integrability for $\ell$
		excludes all nonpositive powers in the Laurent expansion of $\ell$.
		Thus $\ell=\bar z b$ with $b$ antiholomorphic in $\D$, and
		\begin{align}
			\|\bar z b\|_{L^2(\D,w dz)}^2=\int_\D\kappa d^2|b|^2 dz .
		\end{align}
		The Taylor polynomials of $b$ converge in this norm since $d^2$ is
		radial and $\kappa$ is bounded above and below by positive constants.
		Writing $b_N$ for the $N$-th Taylor polynomial of $b$, we obtain
		$\|\ell-\bar z b_N\|_{L^2(\D,w dz)}\to0$.
		Applying \eqref{polynomial-orthogonal} to $b_N$ and using the Cauchy--Schwarz
		inequality, we obtain
		\begin{align}
			\left|\int_\D wA\overline\ell dz\right|
			=\left|\int_\D wA\overline{\ell-\bar z b_N} dz\right|
			\le \|A\|_{L^2(\D,w dz)}\|\ell-\bar z b_N\|_{L^2(\D,w dz)}\to0 .
		\end{align}
		This proves \eqref{division-orthogonal}.
	\end{proof}
	
	\subsection{The weighted derivative estimate}
	\begin{proof}[Proof of Theorem \ref{disk-comparison}]
		Choose $Q$ as in Lemma \ref{division-choice} and write $zP=F-\bar z Q$.	
		Since $Q$ is antiholomorphic, we have $\pz(zP)=\pz F$. Differentiating $A=\pb(zP)+(\pb\log\kappa)zP$,
		using $\Theta=-\pz\pb\log\kappa$ and \eqref{disk-base-eq}, we obtain
		\begin{equation}\label{weighted-derivative-equation}
			\begin{aligned}
				\pz A&=\pb\pz F+(\pb\log\kappa)\pz F-\Theta zP\\
				&=\kappa^{-1}\pb(\kappa\pz F)-\Theta zP
				=-mF-\Theta zP\\
				&=-(\Theta+m)zP-m\bar z Q=:f .
			\end{aligned}
		\end{equation}
		Consider the equation $\pz X=f$ in the sense of distributions on
		$\D\setminus\{0\}$, with $X\in L^2(\D,w dz)$. For every such solution,
		$\ell=X-A$ belongs to the same weighted space and satisfies $\pz\ell=0$
		on the punctured disk. By \eqref{division-orthogonal},
		$\int_\D wA\overline\ell dz=0$, so orthogonality gives
		\begin{equation}\label{weighted-minimal-solution}
			\int_\D w|X|^2 dz
			=\int_\D w|A|^2 dz+\int_\D w|X-A|^2 dz .
		\end{equation}

		Next we construct a solution of $\pz X=f$ with the
		required norm bound.
		On the punctured disk $\D\setminus\{0\}$, write $w=e^{-\phi}$.
		Then
		\[
		\phi=-\log\kappa-2\log d+\log|z|^2,\qquad
		\pz\pb\phi=\Theta+2/d^2>0 .
		\]
		By \eqref{weighted-derivative-equation}, $f=O(|z|)$ near the origin
		and $f$ is bounded near the circle, so
		$\int_\D |f|^2w/(\pz\pb\phi) dz<\infty$.
		By H\"ormander's weighted $L^2$ estimate \cite{Hormander1965Acta},
		the equation $\pb u=\overline f$ on the punctured disk has a solution satisfying
		\[
		\int_\D |u|^2w dz\le
		\int_\D\frac{|f|^2}{\Theta+2/d^2} w dz .
		\]
		Since $\pz\overline u=f$ and $|\overline u|=|u|$, taking $X=\overline u$ in \eqref{weighted-minimal-solution} yields
		\begin{equation}\label{minimal-est}
			\int_\D w|A|^2 dz\le\int_\D w|u|^2dz
			\le\int_\D\frac{|f|^2}{\Theta+2/d^2} w dz .
		\end{equation}
		By \eqref{weighted-derivative-equation} and the triangle
		inequality, $|f|\le |z|\bigl((\Theta+m)|P|+m|Q|\bigr)$.
		Applying the Cauchy--Schwarz inequality, we obtain
		\begin{align}
			|f|^2\le |z|^2\Bigl(\sqrt{\Theta+m}\bigl(\sqrt{\Theta+m}|P|\bigr)+\sqrt m\bigl(\sqrt m|Q|\bigr)\Bigr)^2
			\le |z|^2(\Theta+2m)\bigl((\Theta+m)|P|^2+m|Q|^2\bigr).
		\end{align}
		The two bounds in \eqref{disk-hyp} give
		\begin{align}
			1-\frac{\Theta+2m}{\Theta+2/d^2}
			=\frac{2(1-md^2)}{2+\Theta d^2}
			\ge\frac{2(1-\sigma)}{L+2}=:\varepsilon>0 .
		\end{align}
		Substituting both inequalities into \eqref{minimal-est} and using
		$w|z|^2=\kappa d^2$, we obtain
		\begin{align}\label{weight-A}
			\int_\D d^2\kappa^{-1}|\pb(\kappa P)|^2 dz=\int_\D w|A|^2 dz \le (1-\varepsilon)\int_\D d^2\kappa\bigl((\Theta+m)|P|^2+m|Q|^2\bigr) dz .
		\end{align}
		
		Since $P,Q\in H^1(\D;\C)$, it follows from \eqref{division}
		that the functions $X_1,X_2$ defined in \eqref{comparison-functions}
		belong to $H^1(\D;\C)$. By the parallelogram identity,
		\eqref{division-energy} and \eqref{weight-A}, we obtain
		\[
		\begin{aligned}
			\mathcal Q_{\kappa,m}(X_1)+\mathcal Q_{\kappa,m}(X_2)-\mathcal Q_{\kappa,m}(F)
			& =\frac12\bigl(\mathcal Q_{\kappa,m}(F_+)+\mathcal Q_{\kappa,m}(F_-)
			-2\mathcal Q_{\kappa,m}(F)\bigr)\\
			&\le -\frac{\varepsilon}{2}\int_\D d^2\kappa
			\bigl((\Theta+m)|P|^2+m|Q|^2\bigr) dz\\
			&\le -\frac{\varepsilon}{4}\int_\D d^2\kappa m|F|^2 dz ,
		\end{aligned}
		\]
		where the last inequality follows from
		$|F|^2=|zP+\bar z Q|^2\le2(|P|^2+|Q|^2)$.
		This proves \eqref{disk-strict}.
	\end{proof}
	
	\section[Proof of the main theorem]{Proof of Theorem \ref{main}}\label{proofmain}
	
	Suppose that $\nabla u(p_0)=0$ for some $p_0\in\Omega$. Choose the
	parameter in \eqref{conformal} so that $\Psi(0)=p_0$, and put $F=F_W$
	for $W=J\nabla u$. Since $E_\mu(W)=0$ by Lemma \ref{hodge},
	it follows from \eqref{form-physical}, \eqref{gradPDE} and
	\eqref{gradnorms} that
	\begin{equation}\label{physical-summary}
		\begin{gathered}
			F(0)=0,\qquad -\pb(\kappa\pz F)=\kappa mF,\qquad
			\mathcal Q_{\kappa,m}(F)=0,\\
			\pz F,  \sqrt\rho F\in L^2(\D),\qquad m=\mu\rho/4 \in L^r(\D).
		\end{gathered}
	\end{equation}
	Here $\kappa$ is bounded above and below by positive constants,
	$F$ and $\rho$ are smooth in the interior of $\D$. 
	We divide the proof into four steps.

	{\bfseries (i) The comparison on scaled disks.}
	In order to apply Theorem \ref{disk-comparison} with the required smooth $F$, we first
	work on scaled disks of radius $R<1$.
	For $0<R<1$ set
	\begin{align}
		F_R(z)=F(Rz),\qquad \kappa_R(z)=\kappa(Rz),\qquad
		\rho_R(z)=R^2\rho(Rz),\qquad m_R=\mu\rho_R/4 .
	\end{align}
	All these rescaled functions are smooth on $\overline{\D}$. 
	The identity $-\pb(\kappa\pz F)=\kappa mF$ gives
	$-\pb(\kappa_R\pz F_R)=\kappa_Rm_RF_R$.
	By using $\kappa=(q\circ\Phi)^{-1}$ and the curvature formula for
	$q|d\zeta|^2$, we have
	\begin{equation}\label{physical-curvature}
		\Theta=-\pz\pb\log\kappa
		=|\Phi'|^2\bigl(\partial_\zeta\partial_{\bar\zeta}\log q\bigr)
		\circ\Phi
		=-\tfrac12(K\circ\Psi)\rho,\qquad \Theta_R(z)=R^2 \Theta(Rz).
	\end{equation}
	From $R(1-|z|^2)\leq1-|Rz|^2$ and Lemma \ref{pointwise-density}, 
	we obtain constants independent of $R$ such that
	\[
	m_R d^2\leq \sigma:=\frac{j'^2_{1,1}}{4}<1,\qquad
	0\leq \Theta_R d^2\leq L:=\frac{|\Omega|}{2\pi}
	\sup_{\overline\Omega}|K| .
	\]
	Apply Theorem \ref{disk-comparison} to $F_R$ and write
	$\mathcal Q_R=\mathcal Q_{\kappa_R,m_R}$. We obtain $X_{1,R}$ and
	$X_{2,R}$ with boundary values $\gamma_i F_R$, where
	$\gamma_1=\cos\theta$, $\gamma_2=\sin\theta$, such that
	\begin{equation}\label{strict-radii}
		\sum_{i=1}^2\mathcal Q_R(X_{i,R})
		\leq\mathcal Q_R(F_R)-c_*\int_\D d^2\kappa_Rm_R|F_R|^2dz,
		\qquad c_*=\frac{1-\sigma}{2(L+2)}>0 .
	\end{equation}
	It is straightforward to verify that for every $1\le p<\infty$ and $g\in L^p(\D)$, we have
	$R g(Rz)\to g(z)$ in $L^p(\D)$ as $R\to 1$. In particular
	\begin{align}\label{eq:aaa1}
		\pz F_R\to \pz F,\qquad\sqrt{\kappa_Rm_R} F_R=R(\sqrt{\kappa m}F)(R\cdot)\to\sqrt{\kappa m}F\quad\text{in }L^2(\D).
	\end{align}
	The Riemann map extends continuously to the circle since the
	boundary is Jordan, so $\kappa_R\to\kappa$ uniformly. The right-hand
	side of \eqref{strict-radii} therefore tends to
	\begin{equation}\label{negative-limit}
		\mathcal Q_{\kappa,m}(F)-c_*\int_\D d^2\kappa m|F|^2 dz
		=-c_*\int_\D d^2\kappa m|F|^2 dz<0 .
	\end{equation}
	Here $F$ is nonzero since $u$ is a nonconstant eigenfunction, and
	$d^2\kappa m>0$ in the open disk. Therefore, for $R$ sufficiently close to one, 
	\eqref{strict-radii} and \eqref{negative-limit} give
	\begin{align}\label{qr-nagative}
		\sum_{i=1}^2\mathcal Q_R(X_{i,R})\le -\frac{c_*}{2}\int_\D d^2\kappa m|F|^2 dz < 0.
	\end{align}
	
	{\bfseries (ii) Uniform estimates for the zero-boundary corrections.}
	Recall from \eqref{physical-summary} that
	$\pz F,\sqrt\rho F\in L^2(\D)$, whereas $F$ need not belong
	to $H^1(\D)$. We therefore cannot expect a uniform $H^1$ bound
	for $X_{i,R}$ as $R\to1$. Since $X_{i,R}$ has boundary value
	$\gamma_i F_R$, we shall derive a uniform $H^1$ bound for the differences
	\[
		X_{i,R}-\beta_i F_R\in H^1_0(\D;\C),\qquad i=1,2,
	\]
	where $\beta_i$ is a smooth extension of $\gamma_i$ to $\overline\D$.
	Choose a real $\chi\in C^\infty(\overline\D)$ equal to zero near $0$ and to one near $\partial\D$. For $z\ne0$ set
	\begin{equation}\label{boundary-multipliers}
		\beta_1=\frac{\chi}{2}(\bar z+\bar z^{-1}),\qquad
		\beta_2=\frac{\chi}{2i}(\bar z^{-1}-\bar z),\qquad
		\beta_i|_{\partial\D}=\gamma_i ,
	\end{equation}
	and put $\beta_i(0)=0$. Both functions are smooth on $\overline\D$
	and antiholomorphic near the circle, so $\pz\beta_i$ has compact support in $\D$.

		For $0<R<1$, set
		\begin{equation}\label{radial-correction-split}
			G_{i,R}=\beta_i F_R,\qquad \xi_{i,R}=X_{i,R}-G_{i,R}\in H^1_0(\D;\C).
		\end{equation}
		Indeed, both $X_{i,R}$ and $G_{i,R}$ belong to $H^1$ and have boundary value
		$\gamma_i F_R$ by \eqref{boundary-multipliers} and the construction of $X_{i,R}$.
		By the product rule, we have
		\begin{align}
			\pz G_{i,R}=(\pz\beta_i)F_R+\beta_i\pz F_R,\qquad \sqrt{\kappa_Rm_R} G_{i,R}=\beta_i\sqrt{\kappa_Rm_R} F_R .
		\end{align}
		Since $\pz\beta_i$ has compact support in $\D$ and
		$F_R\to F$ uniformly on compact subsets, we have $(\pz\beta_i)F_R\to(\pz\beta_i)F$
		in $L^2(\D)$. Together with the $L^2$ convergence of $\pz F_R$ and
		$\sqrt{\kappa_Rm_R} F_R$ in \eqref{eq:aaa1}, we have
		\begin{equation}\label{base-convergence}
			\pz G_{i,R}\to\pz(\beta_i F),\qquad \sqrt{\kappa_Rm_R} G_{i,R}\to\sqrt{\kappa m} \beta_i F\quad\text{in }L^2(\D).
		\end{equation}
		
		To estimate $\xi_{i,R}$ uniformly in $R$, we first show
		that \eqref{strict-dir-form} holds for $\mathcal Q_R$ with the same
		constant $c_\Omega$. For $\xi\in H^1_0(\D;\C)$, extend
		$\xi(\cdot/R)$ by zero from $R\D$ to $\D$, that is
		\[
		\widetilde\xi(z)=
		\begin{cases}
			\xi(z/R),& |z|<R,\\
			0,& R\le |z|<1
		\end{cases}
		\qquad\text{belongs to }H^1_0(\D;\C).
		\]
		Changing variables and using \eqref{strict-dir-form}, we obtain
		\begin{equation}\label{radial-coercivity}
			\begin{aligned}
				\mathcal Q_R(\xi) =\mathcal Q_{\kappa,m}(\widetilde\xi)
				\ge c_\Omega\|\nabla\widetilde\xi\|_{L^2(\D)}^2
				=c_\Omega\|\nabla\xi\|_{L^2(\D)}^2 .
			\end{aligned}
		\end{equation}
		Expanding the energy of $X_{i,R}=G_{i,R}+\xi_{i,R}$, we have
		\begin{equation}\label{radial-energy-expansion}
			\begin{aligned}
				\mathcal Q_R(X_{i,R})
				=\mathcal Q_R(G_{i,R})+\mathcal Q_R(\xi_{i,R})+2\operatorname{Re}\int_\D\kappa_R
				\bigl(\pz G_{i,R} \overline{\pz\xi_{i,R}}
				-m_R G_{i,R} \overline{\xi_{i,R}}\bigr) dz .
			\end{aligned}
		\end{equation}
		By \eqref{base-convergence} and the uniform bound on $\kappa_R$, we have
		\begin{equation}\label{eq:aabb1}
			\|\sqrt{\kappa_R}\pz G_{i,R}\|_{L^2(\D)}
			+\|\sqrt{\kappa_Rm_R}G_{i,R}\|_{L^2(\D)}\le C,
			\qquad |\mathcal Q_R(G_{i,R})|\le C .
		\end{equation}
		Since $\kappa_Rm_R$ is bounded in $L^r(\D)$, H\"older's inequality and the Sobolev embedding give
		\begin{equation}\label{eq:aabb2}
			\|\sqrt{\kappa_Rm_R}\xi_{i,R}\|_{L^2(\D)}
			\le \|\kappa_Rm_R\|_{L^r(\D)}^{1/2}\|\xi_{i,R}\|_{L^{2r/(r-1)}(\D)}
			\le C\|\nabla\xi_{i,R}\|_{L^2(\D)} .
		\end{equation}
		Applying Cauchy--Schwarz to the integral term in \eqref{radial-energy-expansion},
		together with \eqref{eq:aabb1} and \eqref{eq:aabb2}, we have
		\begin{equation}
			\begin{aligned}
				&\left|2\operatorname{Re}\int_\D\kappa_R
				\bigl(\pz G_{i,R} \overline{\pz\xi_{i,R}}
				-m_R G_{i,R} \overline{\xi_{i,R}}\bigr) dz\right|\\
				&\quad\le 2\|\sqrt{\kappa_R} \pz G_{i,R}\|_{L^2(\D)}
				\|\sqrt{\kappa_R} \pz\xi_{i,R}\|_{L^2(\D)}
				+2\|\sqrt{\kappa_Rm_R} G_{i,R}\|_{L^2(\D)}
				\|\sqrt{\kappa_Rm_R} \xi_{i,R}\|_{L^2(\D)}\\
				&\quad\le C\|\nabla\xi_{i,R}\|_{L^2(\D)}
				\le \frac{c_\Omega}{2}\|\nabla\xi_{i,R}\|_{L^2(\D)}^2+C,
			\end{aligned}
		\end{equation}
		where the last inequality follows from Young's inequality.
		Substituting this bound into \eqref{radial-energy-expansion},
		summing over $i$ and using \eqref{qr-nagative}, \eqref{radial-coercivity} and \eqref{eq:aabb1},
		we obtain
		\begin{align}
			0>\sum_{i=1}^2\mathcal Q_R(X_{i,R}) &\ge -2C + c_\Omega\sum_{i=1}^2\|\nabla\xi_{i,R}\|_{L^2(\D)}^2 - \frac{c_\Omega}{2}\sum_{i=1}^2\|\nabla\xi_{i,R}\|_2^2-2C' \\
			&\ge \frac{c_\Omega}{2}\sum_{i=1}^2
			\|\nabla\xi_{i,R}\|_{L^2(\D)}^2-C .
		\end{align}
		Hence $\|\nabla\xi_{i,R}\|_{L^2(\D)}$ is uniformly bounded for $i=1,2$,
		so Poincar\'e's inequality implies
		\begin{equation}\label{correction-uniform}
			\|\xi_{i,R}\|_{H^1(\D)}\le C\|\nabla\xi_{i,R}\|_{L^2(\D)}\le C .
		\end{equation}

		{\bfseries (iii) Passage to the limit.}
		We now construct $X_1$ and $X_2$ satisfying
		$X_i-\beta_i F\in H^1_0(\D;\C)$ and show that their total energy
		remains strictly negative. By \eqref{correction-uniform}, weak
		compactness in $H^1_0(\D;\C)$ and the compact Sobolev embedding,
		we can choose a common sequence of $R\to 1$, still denoted by $R$, and functions
		$\xi_1,\xi_2\in H^1_0(\D;\C)$ such that
		\begin{equation}\label{radial-correction-limits}
			\xi_{i,R}\rightharpoonup\xi_i\ \text{in }H^1_0(\D;\C),\qquad
			\xi_{i,R}\to\xi_i\ \text{in }L^{2r/(r-1)}(\D).
		\end{equation}
		We set $X_i=\beta_iF+\xi_i$. H\"older's inequality
		and $|\sqrt a-\sqrt b|^2\le |a-b|$ for $a,b\ge0$ give
		\[
		\begin{aligned}
			\|\sqrt{\kappa_Rm_R} \xi_{i,R}-\sqrt{\kappa m} \xi_i\|_{L^2(\D)}
			&\le \|\kappa_Rm_R\|_{L^r(\D)}^{1/2}\|\xi_{i,R}-\xi_i\|_{L^{2r/(r-1)}(\D)}\\
			&\quad+\|\kappa_Rm_R-\kappa m\|_{L^r(\D)}^{1/2}\|\xi_i\|_{L^{2r/(r-1)}(\D)}
			\longrightarrow0 .
		\end{aligned}
		\]
		Here the two terms tend to zero by \eqref{radial-correction-limits}
		and $\kappa_Rm_R\to \kappa m$ in $L^r$, respectively. Using  $X_{i,R}=G_{i,R}+\xi_{i,R}$
		and $\sqrt{\kappa_Rm_R} G_{i,R}\to\sqrt{\kappa m} \beta_i F$ in \eqref{base-convergence}, we have
		\begin{align}\label{xir-strong-con}
			\sqrt{\kappa_Rm_R} X_{i,R}\to\sqrt{\kappa m} X_i
			\quad\text{in }L^2(\D).
		\end{align}
		For the derivative term, \eqref{base-convergence} and
		\eqref{radial-correction-limits} give
		\begin{align}\label{xir-weak-con}
			\pz X_{i,R}=\pz G_{i,R}+\pz\xi_{i,R}
			\rightharpoonup \pz(\beta_iF)+\pz\xi_i=\pz X_i
			\quad\text{in }L^2(\D).
		\end{align}
		Thus uniform convergence of $\sqrt{\kappa_R}$ gives $\sqrt{\kappa_R} \pz X_{i,R}\rightharpoonup \sqrt\kappa\pz X_i$
		in $L^2(\D)$,
		so weak lower semicontinuity and strong convergence in \eqref{xir-strong-con} give
		\begin{equation}
			\begin{aligned}
				\|\sqrt\kappa\pz X_i\|_{L^2(\D)}
				\le\liminf_{R\to 1}\|\sqrt{\kappa_{R}} \pz X_{i,R}\|_{L^2(\D)},\qquad
				\|\sqrt{\kappa m}X_i\|_{L^2(\D)}
				=\lim_{R\to1}\|\sqrt{\kappa_{R}m_{R}} X_{i,R}\|_{L^2(\D)} .
			\end{aligned}
		\end{equation}
		Thus we have
		$\pz X_i,\sqrt\rho X_i\in L^2(\D)$, and \eqref{qr-nagative} gives
		\begin{align}
			\sum_{i=1}^2\mathcal Q_{\kappa,m}(X_i)=\sum_{i=1}^2 \left(\|\sqrt\kappa\pz X_i\|_{L^2(\D)}^2-\|\sqrt{\kappa m}X_i\|_{L^2(\D)}^2\right)\le \liminf_{R\to 1}\sum_{i=1}^2 \mathcal Q_{R}(X_{i,R})< 0.
		\end{align}
		In summary, we have
		\begin{equation}
			\begin{aligned}\label{limiting-fields}
				& X_i-\beta_iF=\xi_i\in H^1_0(\D;\C),\qquad \sum_{i=1}^2\mathcal Q_{\kappa,m}(X_i)<0, \\
				& \beta_i\in C^\infty(\overline{\D})\text{ be real on }\partial\D,\qquad \pz X_i,\sqrt\rho X_i\in L^2(\D).
			\end{aligned}
		\end{equation}

		{\bfseries (iv) The final contradiction.}
		For $i=1,2$, let $Z_i$ be the tangent field with rescaled disk
		coefficient $F_{Z_i}=X_i$. Identity \eqref{energy} gives
		\begin{equation}
			\begin{aligned}
				\|Z_i\|_{L^2(\Omega)}^2
				&=\int_\D\rho\kappa |X_i|^2 dz
				\le \|\kappa\|_{L^\infty(\D)}\|\sqrt\rho X_i\|_{L^2(\D)}^2,\\
				\|\diver Z_i\|_{L^2(\Omega)}^2+\|\curl Z_i\|_{L^2(\Omega)}^2
				&=4\int_\D\kappa|\pz X_i|^2 dz
				\le 4\|\kappa\|_{L^\infty(\D)}\|\pz X_i\|_{L^2(\D)}^2 .
			\end{aligned}
		\end{equation}
		Both bounds are finite since $\sqrt\rho X_i,\pz X_i\in L^2(\D)$
		by \eqref{limiting-fields} and $\kappa$ is bounded. Since $F=F_W$, \eqref{limiting-fields} gives
		\begin{align}
			F_{Z_i}-\beta_iF_W=X_i-\beta_iF=\xi_i\in H^1_0(\D;\C).
		\end{align}
		As $W=J\nabla u\in\X$ by Lemma \ref{hodge} and $\beta_i$ is smooth
		with real boundary values,
		Lemma \ref{admissible} gives $Z_i\in\X$.
		Consequently Lemma \ref{hodge}, \eqref{form-physical} and \eqref{limiting-fields} imply
		\begin{align}
			0\leq E_\mu(Z_1)+E_\mu(Z_2)=4\sum_{i=1}^2\mathcal Q_{\kappa,m}(X_i)<0 .
		\end{align}
		This contradiction proves $\nabla u(p)\ne0$ at every interior point.
		Since $u$ is continuous on $\overline\Omega$, its maximum and minimum
		are attained only on the boundary. This completes the proof.
		
		\medskip\medskip
		{\noindent\textbf{AI disclosure.}}
		This paper continues our work on the hot spots conjecture in
		two-dimensional space forms \cite{DJYZ2026Arxiv}. The idea of comparing
		energies by means of two boundary multipliers on the disk comes from
		that work. We used ChatGPT (OpenAI) to help us calculate the strict two-multiplier inequality.
		We also used it to check the grammar throughout the manuscript.
		The authors have reviewed all AI-assisted content and take full
		responsibility for the mathematical results and the final manuscript.

	\end{document}